\documentclass{amsart}

\usepackage{amsmath}
\usepackage[letterpaper, margin=1.1in]{geometry}
\usepackage{amsfonts}
\usepackage{amssymb,enumerate}
\usepackage{amsthm}
\usepackage{comment}
\usepackage{color}
\usepackage[all]{xy}
\usepackage{lineno}
\theoremstyle{definition}
\newtheorem{lemma}{Lemma}[section]
\newtheorem{cor}[lemma]{Corollary}
\newtheorem{prop}[lemma]{Proposition}
\newtheorem{thm}[lemma]{Theorem}

\newtheorem{defn}[lemma]{Definition}
\newtheorem{examp}[lemma]{Example}

\usepackage[backend=bibtex]{biblatex}
\DeclareMathOperator{\Spec}{Spec}
\DeclareMathOperator{\Max}{Max}
\DeclareMathOperator{\Tr}{Tr}

\DeclareMathOperator{\Div}{Div}
\DeclareMathOperator{\Int}{int}
\DeclareMathOperator{\coht}{coht}
\DeclareMathOperator{\Min}{Min}

\newcommand{\Z}{\mathbb{Z}}
\newcommand{\N}{\mathbb{N}}
\newcommand{\Q}{\mathbb{Q}}

\numberwithin{equation}{section}

\begin{document}
\author{Bradley Stich}
\address{School of Mathematical and Statistical Sciences\\
	Clemson University\\
	Clemson, SC}
\email[B.~Stich]{bstich@clemson.edu}
%\subjclass[2010]{Primary: 13C05, 13A15, 13C13}
\title{Weak invertible-prime and divisorial factorization}
\begin{abstract}
In this paper, we define and analyze two ideal-theoretic factorization properties. In the first section, we investigate almost Dedekind domains with \textit{weak invertible-prime factorization}, where we require that each noninvertible, nonzero ideal of $R$ to have a factorization of the form $J \prod_{i=1}^n P_i^{e_i}$, where $J$ is invertible, the $P_i$ are prime ideals and $e_i$ are positive integers. We prove that an almost Dedekind domain with weak invertible-prime factorization must be Dedekind. In the second section, we investigate domains with \textit{divisorial factorization}, where we require that each ideal $I$ factors as $I = I_vB$ for some ideal $B$ of $R$, and give a topological characterization for this phenomenon in the case that $R$ is an SP-domain with nonzero Jacobson radical. We also characterize divisorial factorization in the cases of generalized Dedekind domains and integrally closed Noetherian domains (that is, Noetherian Krull domains).
\end{abstract}
\maketitle

One of the many characterizations for Dedekind domains $R$ is that every nonzero, proper ideal of $R$ factors (uniquely) as a product of prime ideals. This important characterization motivates the recent interest in classifying domains in terms of their ideal factorization properties. In \cite{Popescu}, Popescu and Gabelli characterized generalized Dedekind domains as the domains with the property that every divisorial ideal is of the form $J P_1 \cdots P_n$, where $J$ is a fractional invertible ideal of $R$ and $\{P_1 ,\dots, P_n\}$ is a nonempty set of pairwise comaximal prime ideals of $R$. In \cite{Olberding1}, Olberding defined Zerlegung Prim- und Umkehrbaridealen (ZPUI) rings as the rings in which every proper ideal $I$ factors as $J P_1 \dots P_n$, where $J$ is an invertible ideal of $R$ and $\{P_1 ,\dots, P_n\}$ is a nonempty set of prime ideals of $R$. In \cite{Olberding2}, Olberding characterizes ZPUI domains as exactly the h-local strongly discrete Pr\"ufer domains. Another generalization of Dedekind domains is the class of SP-domains, which was introduced in \cite{vaughan1978factoring}. An SP-domain is a domain in which every ideal factors as a product of radical ideals. SP-domains are necessarily almost Dedekind, and they were first characterized in \cite{olberding2005factorization}. The interested reader may find more examples of domains defined by factorization type in \cite{pinched1}, \cite{pinched2} and \cite{ISP}. 

In Chapter 5 of \cite{Factoringideals}, the authors define a domain $R$ to have pseudo-Dedekind factorization if every nonzero, noninvertible ideal of $R$ takes the form $J P_1 \dots P_m$, where $J$ is an invertible ideal and the $P_i$ are pairwise comaximal prime ideals, with at least one prime in the product. There, it is proved that an almost Dedekind domain having pseudo-Dedekind factorization is necessarily Dedekind.

The purpose of this paper is to investigate formally weaker factorization properties in different contexts. In the first section, we investigate almost Dedekind domains with \textit{weak invertible-prime factorization}. Now, we only require that each noninvertible, nonzero ideal of $R$ to have a factorization of the form $J \prod_{i=1}^n P_i^{e_i}$, where $J$ is invertible, the $P_i$ are prime ideals and $e_i$ are positive integers. We prove that an almost Dedekind domain with weak invertible-prime factorization must be Dedekind. 
In the second section, we investigate domains with \textit{divisorial factorization}, where we require that each ideal $I$ factors as $I = I_vB$ for some ideal $B$ of $R$, and give a topological characterization for this phenomenon in the case that $R$ is an SP-domain with nonzero Jacobson radical. Along the way, we give topological descriptions of the invertible and divisorial radical ideals of such SP-domains. We also characterize divisorial factorization in the cases of generalized Dedekind domains and integrally closed Noetherian domains (that is, Noetherian Krull domains).

\section{Weak invertible-prime factorization}

First, we fix some notation. Let $R$ be a domain. We denote the set of prime ideals of $R$ by $\Spec(R)$ and the set of maximal ideals of $R$ by $\Max(R)$. We denote the Jacobson radical of $R$ by $J(R)$. Given an ideal $I$ of $R$, we define the overring $\Gamma(I) := \bigcap \{R_M : I \subseteq M \in \Max(R)\}$ as in \cite{Factoringideals}. The variety of $I$ is the set $V(I) = \{P \in \Spec(R): I \subseteq P\}$, and the minimal primes of $I$ are denoted by $\Min(I)$. The divisorial closure of a nonzero ideal $I$ is $I_v = (I^{-1})^{-1}$, and the trace of $I$ is $\Tr(I) = II^{-1}$. If $A$ is a subset of a topological space $X$, we denote the interior of $A$ by $\Int(A)$, and the closure of $A$ by $\overline{A}$. 

    A major part of the root system of multiplicative ideal theory can be traced back to Dedekind domains. 
    These rings may fail to have unique factorization, however, they have the redeeming quality that every proper ideal admits a unique factorization into prime ideals. This property characterizes Dedekind domains and, in fact, the uniqueness assumption is not necessary. The following definition is a generalization of this idea. When considering factorization of elements into prime elements, we do not (and cannot) require units to factor into primes. In our analogy, invertible ideals will play the part of units, and we will only require that every noninvertible ideal of $R$ factors into an invertible ideal times a product of primes, perhaps with repeated factors. 
    
\begin{defn}
    Let $R$ be a domain. We say that $R$ has weak invertible-prime factorization if every noninvertible ideal $I$ of $R$ has a factorization $I = JP_1\dots P_n$, where $J$ is an invertible ideal of $R$ and the $P_i$ are (not necessarily distinct) prime ideals. 
\end{defn}

    The main goal of this section is to characterize the almost Dedekind domains with weak invertible-prime factorization. In the context of $1$-dimensional domains, weak invertible-prime factorization is very similar to weak factorization defined below.

\begin{defn}
    A domain $R$ has weak factorization if every nondivisorial ideal $I$ of $R$ factors as $I = I_vM_1 \dots M_n$ for some (not necessarily distinct) maximal ideals $M_i$ of $R$. 
\end{defn}

Weak factorization was first introduced in \cite{fontana2006factoring} and thoroughly studied in Chapter 4 of \cite{Factoringideals}. If a domain $R$ with weak factorization also has the property that all its divisorial ideals are invertible, then it is clear that $R$ has weak invertible-prime factorization. 

\begin{defn}
    A domain $R$ is a G-Dedekind domain if every divisorial ideal (equivalently, fractional divisorial ideal) of $R$ is invertible. 
\end{defn}

G-Dedekind domains were first introduced in \cite{GDedekind} and are also known as pseudo-Dedekind domains, see \cite{anderson1989pseudo}. We will use their original name, G-Dedekind domains, in part to avoid confusion with the unrelated concept of pseudo-Dedekind factorization.

In \cite{TopInvariants}, the authors prove that an SP-domain $R$ with $J(R) \ne (0)$ is G-Dedekind if and only if the space $\Max(R)$, equipped with the inverse topology, is extremally disconnected (recall that a topological space $X$ is extremally disconnected if the closure of each open set of $X$ is open). We will reprove this result using different methods as part of the discussion in Section 2.

We begin with an easy, but useful lemma. 

\begin{lemma}
    Let $R$ be a $1$-dimensional domain and $J \subsetneq R$ a proper ideal. Let $S = \{1 + j : j \in J\}$. Then $S$ is a multiplicatively closed set, and $\Max(S^{-1}R) = \{S^{-1}M: J \subseteq M \in \Max(R)\}$. Moreover, $S^{-1}R = \Gamma(J)$. 
\end{lemma}

\begin{proof}
    It is clear that $S$ is multiplicatively closed. To show that $\Max(S^{-1}R) = \{S^{-1}M: J \subseteq M \in \Max(R)\}$, it suffices to show that the only maximal ideals of $R$ that meet $S$ are those that do not contain $J$. Let $M$ be a maximal ideal of $R$ and suppose that $M \cap S \ne \emptyset$. Then $1 + j = m \in M$ for some $j \in J$. Hence, $1 = m - j$ implies that $j \notin M$, and so $J \not\subseteq M$. Now, suppose that $J \not\subseteq M$. Then $M + J = R$ implies that $m + j = 1$ for some $m \in M$ and $j \in J$. It follows that $m = 1 - j \in M \cap S$. Hence, $\Max(S^{-1}R) = \{S^{-1}M: J \subseteq M \in \Max(R)\}$.

    Let $T = S^{-1}R$, then we have that 
    \begin{equation*}
        T =\bigcap_{P \in \Max(T)} T_P = \bigcap_{J \subseteq M \in \Max(R)} T_{MT} = \bigcap_{J \subseteq M \in \Max(R)} R_M = \Gamma(J).
    \end{equation*}
\end{proof}

\begin{defn}
    Let $R$ be a domain and $M_0$ a maximal ideal of $R$. We say that $M_0$ is sharp if
    \begin{equation*}
        \bigcap_{M \ne M_0} R_{M} \not\subseteq R_{M_0}.
    \end{equation*}
\end{defn}
See \cite{Factoringideals} for a thorough discussion of sharp maximal ideals. It is well known that for an almost Dedekind domain, a maximal ideal is sharp if and only if it is invertible (this is a porism of Theorem 3 of \cite{GILMER1966331}). %reference for this

\begin{lemma}
    If $R$ is an almost Dedekind domain and $R$ has a unique noninvertible maximal ideal $M'$, then $J(R) = \bigcap \{M: M \in \Max(R) \setminus \{M'\}\}$. 
\end{lemma}

\begin{proof}
    Since $M'$ is noninvertible, it is not sharp. Therefore, 
    \begin{equation*}
        \bigcap_{M \ne M'} R_{M} \subseteq R_{M'}.
    \end{equation*}
    It follows that $R = \bigcap_{M \in \Max(R)} R_M = \bigcap_{M \ne M'} R_{M}$. Now, if $I := \bigcap \{M: M \in \Max(R) \setminus \{M'\}\}$ is not contained in $M'$, then $(I, M') = R$, hence there exists $a \in I$ and $b \in M'$ such that $a + b = 1$. Now, as $a \in M$ for all $M \ne M'$, $b \notin MR_M$ for any $M \ne M'$, hence, $1/b \in R_M$ for all $M \ne M'$. But, this implies that $1/b \in R = \bigcap_{M \in \Max(R)} R_M = \bigcap_{M \ne M'} R_{M}$, so $b \in M'$ is a unit, a contradiction. It follows that $I = J(R)$ as claimed. 
\end{proof}

The following lemma is an immediate consequence of Theorem 4.2.10 of \cite{Factoringideals}.

\begin{lemma}
    An almost Dedekind domain $R$ has weak factorization if and only if every nonzero ideal of $R$ is contained in at most finitely many non-invertible maximal ideals of $R$. 
\end{lemma}

The following three lemmas are probably well-known, but we include their easy proofs for completeness. 

\begin{lemma}
    Let $R$ be a domain and $A,B$ comaximal ideals of $R$. Then $(AB)^{-1} = A^{-1} + B^{-1}$. 
\end{lemma}

\begin{proof}
    As $A + B = R$, there exists $a \in A$ and $b \in B$ such that $a + b = 1$. Let $x \in (AB)^{-1}$. Then $x = x\cdot 1 = x(a+b) = xa + xb$, and note that $xa \in B^{-1}$ and $xb \in A^{-1}$. Therefore, $x \in A^{-1} + B^{-1}$, so $(AB)^{-1} \subseteq A^{-1} + B^{-1}$. 

    If $x \in A^{-1}$ and $y \in B^{-1}$, then we have 
    \begin{align*}
        (x+y)AB & = xAB + yAB \\
                & = (xA)B + (yB)A \\
                & \subseteq B + A \\
                & = R.
    \end{align*}
    Thus, $x + y \in (AB)^{-1}$, hence $(AB)^{-1} = A^{-1} + B^{-1}$.
\end{proof}

\begin{lemma}
    Let $R$ be a Pr\"ufer domain and $M$ a noninvertible maximal ideal of $R$. Then $(M^{k})^{-1} = R$ for all $k \in \N$. 
\end{lemma}

\begin{proof}
    First, we will show that $M^{-1} = R$. If not, then there exists $t \in M^{-1} \setminus R$. Consider the ideal $J = (R: (1,t)) = (1,t)^{-1}$. Then $J$ is an invertible ideal of $R$ since $(1,t)$ is a finitely generated fractional ideal of the Pr\"ufer domain $R$. Also, $M \subseteq J \subseteq R$, so either $J = M$ or $J = R$. However, $J \ne R$ since $t \notin R$, hence, we must have $J = M$. This implies that $M$ is invertible, a contradiction. Thus, $M^{-1} = R$. Now, note that $(M^{2})^{-1} = (R: M^2) = ((R:M):M) = (M^{-1}: M) = (R:M) = M^{-1} = R$. That $(M^k)^{-1} = R$  for all $k \in \N$ follows by induction. 
   %Then $(M^{k+1})^{-1} = (R:M^{k+1}) = ((R:M):M^k) = (M^{-1}: M^k) = (R:M^{k}) = (M^{k})^{-1} = R$. The result follows by induction. 
\end{proof}

\begin{lemma}
    Let $R$ be a domain, $J$ an invertible ideal of $R$, and $B$ an arbitrary ideal of $R$. Then $(JB)^{-1} = J^{-1}B^{-1}$. 
\end{lemma}

\begin{proof}
    We have $(JB)^{-1} = (R: JB) = ((R:B) : J) = (B^{-1}:J)$. Thus, $x \in (JB)^{-1}$ if and only if $xJ \subseteq B^{-1}$, which is if and only if $xJJ^{-1} \subseteq J^{-1}B^{-1}$. Since $J$ is invertible, $JJ^{-1} = R$, so this is equivalent to $xR \subseteq J^{-1}B^{-1}$. Hence, $(JB)^{-1} = J^{-1}B^{-1}$.
\end{proof}

Now we are ready to connect the notions of weak invertible-prime factorization, weak factorization and G-Dedekind domains. 

\begin{lemma}
    Let $R$ be an almost Dedekind domain. Then $R$ has weak invertible-prime factorization if and only if $R$ has weak factorization and $R$ is G-Dedekind.  
\end{lemma}

\begin{proof}
    First, suppose that $R$ has weak invertible-prime factorization, and let $(0) \subsetneq I \subsetneq R$ be an ideal. If $I$ is invertible, then $I$ is also divisorial so there is nothing to check, thus we may assume that $I$ is not invertible. Then $I = JM_1^{e_1} \dots M_n^{e_n}$, for some invertible ideal $J$ of $R$, distinct maximal ideals $M_i$ and $e_i \in \N$. We may further assume that no $M_i$ is invertible. It follows from Lemma 1.9 that $M_i^{-1} = R$ for each $i$. 

    Thus, $I^{-1} = J^{-1}(M_1^{e_1} \dots M_n^{e_n})^{-1} = J^{-1}(\sum_{i=1}^n (M_i^{e_i})^{-1}) = J^{-1}R = J^{-1}$. Hence, $I_v = (I^{-1})^{-1} = (J^{-1})^{-1} = J$. It follows that every divisorial ideal is invertible, and moreover every non-divisorial ideal factors as $I = I_v M_1^{e_1} \dots M_n^{e_n}$, so that $R$ is G-Dedekind and $R$ has weak factorization. 

    If $R$ is G-Dedekind and has weak factorization, then if $I$ is a noninvertible ideal, $I$ is not divisorial, and so $I = I_v M_1^{e_1} \dots M_n^{e_n}$ for some maximal ideals $M_i$ of $R$ and $e_i \in \N$. Since $R$ is G-Dedekind, $I_v$ is invertible, and so $R$ has weak invertible-prime factorization. 
\end{proof}

\begin{lemma}
    Let $R$ be an almost Dedekind domain with $J(R) \ne (0)$. If $R$ has a unique noninvertible maximal ideal, then $R$ has a divisorial ideal that is not invertible. 
\end{lemma}

\begin{proof}
    We will construct a divisorial ideal of $R$ that is not invertible. Let $M_0$ denote the unique noninvertible maximal ideal of $R$, and let $S_1, S_2$ be a partition of $\Max(R) \setminus \{M_0\}$ such that each $S_1$ and $S_2$ are infinite. Let $J_1 = \bigcap_{M \in S_1} M$ and $J_2 = \bigcap_{M \in S_2} M$. Observe that each $J_i$ is a nonzero intersection of invertible maximal ideals, and hence, each $J_i$ is divisorial. Also, if $J_i$ is not contained in $M_0$, then the maximal ideals of $\Gamma(J_i) = \bigcap_{M \in S_i} R_{M_i}$ are all sharp, since $M_0\Gamma(J_i) = \Gamma(J_i)$. Thus, $\Gamma(J_i)$ must be Dedekind. However, $(0) \subsetneq J(R) \subseteq J(\Gamma(J_i))$, which is impossible since $\Gamma(J_i)$ has infinitely many maximal ideals. It follows that $J_i \subseteq M_0$ for each $i = 1,2$. 

    If $M \in S_2$ then $J_1 \not\subseteq M$. Indeed, if $J_1 \subseteq M$ then as $J_1$ is radical, $J_1R_M = MR_M$, and since $M$ is finitely generated, $(J_1:_R M)R_M = (J_1R_M :_{R_M} MR_M) = (MR_M :_{R_M} MR_M) = R_M$, hence $(J_1:_R M) \not\subseteq M$. However, $(J_1:_R M) = \bigcap_{P \in S_1} (P:_R M)$, and for $P \in S_1$, $P \ne M$, hence $(P:_RM) = P$, so $(J_1:_R M) = \bigcap_{P \in S_1} P = J_1 \subseteq M$, a contradiction. By the same argument, if $M \in S_1$ then $J_2 \not\subseteq M$. Thus, $V(J_i) = S_i \cup \{M_0\}$. 

    Finally, we will show that $J_1$ is not invertible. If $J_1$ is invertible, then consider $(J_2:_R J_1) = \bigcap_{Q \in S_2} (Q:_R J_1)$. Since $J_1 \not\subseteq Q$, we have $(Q:_R J_1) = Q$ for each $Q \in S_2$, hence, $(J_2: _R J_1) = \bigcap_{Q \in S_2} Q = J_2$. However, as $J_1$ is finitely generated, we also have $(J_2:_R J_1) R_{M_0} = (J_2R_{M_0} :_{R_{M_0}} J_1R_{M_0}) = (M_0R_{M_0} :_{R_{M_0}} M_0R_{M_0}) = R_{M_0}$, implying that $J_2 = (J_2:_R J_1) \not\subseteq M_0$, a contradiction. It follows that $J_1$ is not invertible (a similar argument shows that $J_2$ is not invertible). Thus, each $J_i$ is a divisorial ideal of $R$ that fails to be invertible. 
\end{proof}

\begin{lemma}
    Let $R$ be a domain with weak invertible-prime factorization. Then every localization of $R$ has weak invertible-prime factorization. 
\end{lemma}

\begin{proof}
     Let $T = S^{-1}R$ be a localization of $R$, and let $I \subsetneq T$ be an ideal. Then $I \cap R$ is an ideal of $R$, and thus $I \cap R = J P_1^{e_1} \dots P_n^{e_n}$ for some invertible ideal $J$ of $R$, prime ideals $P_i$ of $R$ and $e_i \in \N$. Then $I = S^{-1}(I \cap R) = S^{-1}(J P_1^{e_1} \dots P_n^{e_n}) = (S^{-1}J) \prod_{i=1}^n (S^{-1}P_i)^{e_i}$. Note that $S^{-1}J$ is invertible, and $S^{-1}P_i$ is either a prime ideal of $T$ or equal to $T$, depending on whether $P_i \cap S = \emptyset$ or not. Therefore, $I$ is a product of an invertible ideal times a (potentially empty) product of prime ideals, so $T$ has weak invertible-prime factorization. 
\end{proof}

\begin{thm}
    Let $R$ be an almost Dedekind domain. The following conditions are equivalent. 
    \begin{itemize}
        \item[1)] $R$ has weak factorization and is G-Dedekind. 
        \item[2)] $R$ has weak invertible-prime factorization. 
        \item[3)] $R$ is Dedekind. 
    \end{itemize}
\end{thm}

\begin{proof}
    We have already established $1) \iff 2)$. 

    Let $R$ have weak invertible-prime factorization and assume for contradiction that $R$ is not Dedekind. Let $M$ be a noninvertible maximal ideal of $R$, and let $m \in M \setminus \{0\}$. Since $R$ has weak factorization, the ideal $mR$ is contained in only finitely many noninvertible maximal ideals of $R$, say $M= M_1, \dots, M_n$ is the complete list. For each $i > 1$, let $m_i \in M_1 \setminus M_i$. Then the ideal $J = (m, m_2, \dots, m_n)$ is contained in $M_1$ but no other $M_i$. 

    Consider the overring $T = \Gamma(J)$. By Lemma 1.4, $T$ is a localization of $R$ and by Lemma 1.13, $T$ therefore has weak invertible-prime factorization. By Lemma 1.4, $\Max(T) = \{M'T : J \subseteq M' \in \Max(R)\}$, so $M$ survives in $T$ but $M_i$ for $i > 1$ does not. Also, if $MT$ is invertible, then $MT$ is finitely generated, say by $a_1, \dots, a_m$ which may be chosen in $M$, and thus $J_0 = (J, a_1, \dots , a_m) \subseteq M$ is a finitely generated ideal of $R$ with $\sqrt{J_0} = M$, implying that $M$ is sharp in $R$, thus invertible. The contradiction shows that $M$ must be the unique noninvertible maximal ideal of $T$. Since $m \in J \subseteq J(T) = \bigcap \{M'T: J \subseteq M' \in \Max(R)\}$, therefore $J(T) \ne (0)$. This contradicts Lemma 1.12. It follows that $R$ must be Dedekind. 
\end{proof}

\begin{cor}
    Let $R$ be an almost Dedekind domain with weak factorization. If $R$ is not Dedekind, then there exists an integral divisorial ideal of $R$ that is not invertible. 
\end{cor}

\begin{cor}
    Let $R$ be an almost Dedekind domain. Then the following are equivalent. 
    \begin{itemize}
        \item[1)] $R$ is G-Dedekind and the trace of any noninvertible ideal is a product of prime ideals. 
        \item[2)] $R$ is Dedekind.  
    \end{itemize}
\end{cor}

\begin{proof}
    $2) \implies 1)$ is clear. Suppose $1)$ holds and let $(0) \subsetneq I \subsetneq R$ be a proper ideal of $R$. Then $II^{-1} = \prod_{i = 1}^n M_i^{e_i}$ for some maximal ideals $M_i$ of $R$ and $e_i \in \N$. Also, note that $I^{-1}$ is divisorial, and since $R$ is G-Dedekind, this implies that $I^{-1}$ is invertible, with inverse $(I^{-1})^{-1} = I_v$. It follows that $I = I_v\prod_{i=1}^nM_i^{e_i}$, and since $I_v$ is invertible, this shows that $R$ has weak invertible-prime factorization. Thus, $R$ is Dedekind by Theorem 1.14.
\end{proof}

\section{Divisorial factorization}

    In this section, we consider a factorization property which is present in domains with weak factorization and in G-Dedekind domains. Note that if $V$ is a valuation domain with maximal ideal $M$, then if $M$ is invertible, every ideal of $V$ is divisorial, and if $M$ is not invertible, then the set of nondivisorial ideals of $V$ is given by $\{aM : a \in V \setminus \{0\}\}$, by Lemma 2.1.1 of \cite{Factoringideals}. For such an ideal $I = aM$, we have $I_v = (aM)_v = aM_v = aV$, thus, $I = I_vM$. In each case, it follows that $V$ has the property that every nonzero ideal $I$ of $V$ factors as $I = I_vB$ for some ideal $B$ of $V$. The question of determining whether a general domain has this factorization is much more interesting. We will see that for an SP-domain with nonzero radical, the answer depends solely on the topology of $\Max(R)$.

    \begin{defn}
        Let $R$ be a domain. We say that $R$ has divisorial factorization if every nonzero ideal $I$ of $R$ has a factorization $I = I_vB$ for some ideal $B$ of $R$.  
    \end{defn}

\begin{prop}
    Let $R$ be a domain. 
    \begin{itemize}
        \item[1)] If $R$ is a G-Dedekind domain, then for each nonzero ideal $I$ of $R$, $I = I_v\Tr(I)$. In particular, $R$ has divisorial factorization.
        \item[2)] If $R$ is an almost Dedekind domain, then $R$ is a G-Dedekind domain if and only if for each nonzero ideal $I$ of $R$, $I = I_v\Tr(I)$.
    \end{itemize}
\end{prop}

\begin{proof}
    If $R$ is a G-Dedekind domain, then for any nonzero ideal $I$ of $R$, $I_v$ is invertible with inverse $I^{-1}$, so we have $I = RI = (I_v I^{-1})I = I_v \Tr(I)$.
    Now assume that $R$ is an almost Dedekind domain with the property that each nonzero ideal $I$ of $R$ satisfies $I = I_v\Tr(I)$, and let $I$ be a nonzero ideal of $R$. Then $I = I_v \Tr(I) = (I_v I^{-1}) I$, and as $R$ is almost Dedekind, cancellation holds, so we have $R = I_v I^{-1}$. Thus, $I_v$ is invertible, and it follows that $R$ is G-Dedekind. 
\end{proof}

Observe that $G$-Dedekind domains and domains with weak factorization each have divisorial factorization. If $R$ is an almost Dedekind domain and $I$ is a nonzero ideal of $R$ with $I = I_vB$ for some ideal $B$, then we must have $B = (I:_R I_v)$, and so every ideal factors as $I = I_v (I:_R I_v)$. Indeed, clearly $I_v(I:_RI_v) \subseteq I$, and if $I = I_vB$ for some ideal $B$, then $B \subseteq (I:_R I_v)$ and so $I = I_v B \subseteq I_v(I:_R I_v) \subseteq I$, hence $I = I_v(I:_R I_v) = I_vB$. Since $R$ is almost Dedekind, cancellation holds and thus $B = (I:_RI_v)$. 

For a completely integrally closed domain, the divisorial fractional ideals of $R$ form an abelian group, which is denoted $\Div(R)$. The product in this group is given by $A \times_v B := (AB)_v$ for divisorial ideals $A$ and $B$ of $R$. We have $A^{-1} \times_v A = R$ for each divisorial ideal $A$. An almost Dedekind domain is a $1$-dimensional Pr\"ufer domain, hence, it is completely integrally closed. 

In the event that $I = I_v(I:_RI_v)$, we have $I_v = I_v \times_v (I:_RI_v)_v$, and taking the $v$-product with $I_v^{-1}$ yields $R = (I:_RI_v)_v$.
If $I = AB$ for some divisorial ideal $A$ and some ideal $B$ such that $B_v = R$, then $I_v = (A_vB_v)_v = (A_v)_v = A$. Hence, $I = I_vB$. Thus, we have proved the following proposition. 

\begin{prop}
    Let $R$ be an almost Dedekind domain. The following are equivalent for a nonzero proper ideal $I$ of $R$. 
    \begin{itemize}
        \item[1)] $I = AB$ for some divisorial ideal $A$ of $R$ and some ideal $B$ such that $B_v = R$.
        \item[2)] $I = I_vB$ for some ideal $B$ of $R$.
        \item[3)] $I = I_v(I:_RI_v)$. 
    \end{itemize}
\end{prop}

The purpose of the first part of this section is to investigate when an almost Dedekind domain has the factorization $I = I_v(I:_R I_v)$ for each ideal $I$ of $R$. One may take that the two aforementioned disparate classes each have this factorization property as evidence that this property holds for all almost Dedekind domains. We will dispel this notion in due time. In fact, we will see that this property is rare, in a certain sense. 

 Recall that a Boolean space is a compact $0$-dimensional Hausdorff space. The interested reader can see \cite{stone} for the basic theory of such spaces. It is known that if $R$ is a $1$-dimensional Pr\"ufer domain with nonzero Jacobson radical, then $\Max(R)$ is a Boolean space when equipped with the inverse topology, and that given a Boolean space $X$, there exists an SP-domain $R$ with nonzero Jacobson radical such that $\Max(R)$ is homeomorphic to $X$. A basis for the inverse topology on $\Max(R)$ is given by the sets $V(I)$, where $I$ is an invertible ideal of $R$. When $J(R) \ne (0)$, the inverse topology and the Zariski topology on $\Max(R)$ coincide. The isolated points of $\Max(R)$ are the invertible maximal ideals and the noninvertible maximal ideals are the limit points. For details, see \cite{TopInvariants}.

\begin{lemma}
    Let $R$ be an SP-domain with nonzero Jacobson radical. Then a nonzero radical ideal $J$ of $R$ is divisorial if and only if $V(J)$ is the closure of a nonempty open subset $U$ of $\Max(R)$. 
\end{lemma}

\begin{proof}
    First, let $U$ be a nonempty open subset of $\Max(R)$. Let $J_U := \bigcap_{M \in U} M$, so that $V(J_U) = \overline{U}$ is the closure of the open subset $U$ of $\Max(R)$. For each $M \in U$, there exists an invertible ideal $I_M$ such that $M \in V(I_M)$ and $V(I_M) \subseteq U$. Since $R$ is an SP-domain, $\sqrt{I_M}$ is also invertible. Hence, without loss of generality, $I_M$ is a radical invertible ideal. It follows that $U = \bigcup_{M \in U} V(I_M)$. Note that $J_U \subseteq I_M$ for all $M \in U$, hence, $J_U \subseteq \bigcap_{M \in U} I_M$. On the other hand, as $I_M \subseteq M$ for each $M \in U$, we have $\bigcap_{M \in U} I_M \subseteq \bigcap_{M \in U} M = J_U$, and thus, $J_U = \bigcap_{M \in U} M$ is an intersection of invertible ideals. Since $(0) \subsetneq J(R) \subseteq J_U$, it follows that $J_U \ne (0)$, and so $J_U$ is divisorial. 
%% clarify xR\cap R \ne R. Clarify (A \cap B)(A + B) = AB
    On the other hand, if $J$ is a divisorial radical ideal of $R$, we have that $J = \bigcap \{xR : x\in K, J \subseteq xR\}$, where $K$ is the quotient field of $R$. Thus, we can write $J = \bigcap \{xR \cap R: x \in K, J \subseteq xR \cap R\}$, and each ideal $xR \cap R$ is an invertible ideal of $R$. Indeed, for any fractional ideals $A$ and $B$ of $R$, checking locally at each maximal ideal reveals that $AB = (A \cap B)(A + B)$ (here we use that $R$ is Pr\"ufer, so that the localizations at maximal ideals are valuation domains). Applying this fact with $A = xR$ and $B = R$, we obtain $xR = (xR \cap R)(xR + R)$, hence $xR \cap R$ is invertible. Also, since $J \subseteq xR \cap R \subseteq R$, each such ideal $xR \cap R$ is either equal to $R$ or is a radical ideal of $R$. Thus, we have that $J = \bigcap_{i \in \Lambda} J_i$ for some invertible radical ideals $J_i$ of $R$. For each $i \in \Lambda$, $V(J_i)$ is open and nonempty, hence, $\bigcup_{i \in \Lambda} V(J_i)$ is open and nonempty. Finally, observe that $V(J) = V(\bigcap_{i \in \Lambda} J_i) = \overline{\bigcup_{i \in \Lambda} V(J_i)}$ is the closure of an open set. Indeed, set $S = \bigcup_{i \in \Lambda} V(J_i)$, then $\overline{S} = V(\bigcap_{M \in S} M) = V(\bigcap_{i \in \Lambda} (\bigcap_{M \in V(J_i)} M)) = V(\bigcap_{i \in \Lambda} J_i)$. 
\end{proof}

\begin{cor}
    Let $R$ be an SP-domain with nonzero Jacobson radical, and let $J$ be a nonzero radical ideal of $R$. Then $V(J_v) = \overline{\text{int}(V(J))}$. Thus, $J_v = \bigcap_{M \in \overline{\text{int}(V(J))}}M = \bigcap_{M \in \text{int}(V(J))} M$.
\end{cor}

\begin{proof}
    By the same argument used in the proof of the lemma, we have $J_v = \bigcap_{I \in S} I$, where $S$ is the set of invertible radical ideals of $R$ containing $J$. Note that $V(J_v) = V(\bigcap_{I \in S} I) = \overline{ \bigcup_{I \in S} V(I)}$. Since $J \subseteq I$ for each $I \in S$, and $V(I)$ is open, we have $\bigcup_{I \in S}V(I) \subseteq \text{int}(V(J))$. Finally, if $M \in \text{int}(V(J))$, then there exists an invertible $I_M$ such that $I_M$ is radical, and $V(I_M) \subseteq V(J)$. So, $J \subseteq I_M$, hence $I_M \in S$. It follows that $\text{int}(V(J)) \subseteq V(J_v)$, thus $V(J_v) = \overline{\text{int}(V(J))}$. 
\end{proof}

It is perhaps worth noting that Corollary 2.5 shows that if $J$ is a nonzero radical ideal of an SP-domain $R$ with nonzero Jacobson radical, then $J_v = R$ if and only if $\Int(V(J)) = \emptyset$. In other words, if and only if $V(J)$ is nowhere-dense in $\Max(R)$. Also, observe that if $X$ is a topological space and $C$ is a closed subset, then $B := C \setminus \overline{\Int(C)}$ is nowhere dense, since $B \subseteq C \setminus \Int(C)$, which is a closed set, and hence $\overline{B} \subseteq C \setminus \Int(C)$. Note that if $x \in \Int(C \setminus \Int(C))$, then there is an open set $U$ containing $x$ such that $U \subseteq C \setminus \Int(C) \subseteq C$, but this implies that $x \in \Int(C)$, a contradiction. It follows that $\Int(C \setminus \Int(C)) = \emptyset$, hence $\Int(\overline{B}) = \emptyset$, so $B$ is nowhere dense. From this and the above remarks, it follows that for any nonzero radical ideal $J$ of an SP-domain $R$ with nonzero Jacobson radical, we have $(J:_R J_v)_v = R$, since $V((J:_RJ_v)) = \overline{V(I) \setminus V(I_v)} = \overline{V(I) \setminus \overline{\Int(V(I))}}$ is nowhere dense. A more general version of these remarks are proved in \cite{spirito2024residual} as Lemma 4.6 and Proposition 4.7 for certain subsets of the maximal spectrum of strongly discrete Pr\"ufer domains. 

\begin{prop}
    Let $R$ be an almost Dedekind domain and $I$ a nonzero radical ideal of $R$. Let $A$ be an ideal of $R$ containing $I$. Then $I = AB$ for some ideal $B$ of $R$ if and only if $V(I) \setminus V(A)$ is closed in $\Max(R)$ equipped with the Zariski topology. In the event that $I = AB$, we have $B = (I:_RA)$.
\end{prop}

\begin{proof}
    First, observe that $I = A \cap (I:_RA)$. Indeed, it is clear that $I \subseteq A \cap (I:_RA)$. Now, let $x \in A \cap (I:_RA)$. Then $x^2 \in A(I:_RA) \subseteq I$, and since $I$ is radical, this implies that $x \in I$. Hence, $I = A \cap (I:_RA)$.
    We have $(I:_RA) = \big( \bigcap_{M \in V(I)} M : _R A \big) = \bigcap_{M \in V(I)} (M:_R A) = \bigcap_{M \in V(I) \setminus V(A)} M$. 

    Assume that $V(I) \setminus V(A)$ is closed. Then $V((I:_R A)) = V(I) \setminus V(A)$. Thus, $V(A) \cap V((I:_RA)) = \emptyset$, so $A + (I:_R A) = R$. It follows that $I = A \cap (I:_RA) = A(I:_R A)$. 

    Now assume that $V(I) \setminus V(A)$ is not closed. Then there exists $M \in V((I:_RA)) \setminus (V(I)\setminus V(A))$. Thus, $(I:_R A) + A \subseteq M$, and so $A (I:_R A) \subseteq M^2$ is not a radical ideal, and thus, not equal to $I$. 

    Finally, if $I = AB$ for some ideal $B$ of $R$, then $B = (I:_RA)$ follows from the same remarks that preceded Proposition 2.2. 
\end{proof}

\begin{cor}
    Let $R$ be an almost Dedekind domain and $I$ a nonzero radical ideal of $R$. Then $I = I_v (I:_R I_v)$ if and only if $V(I) \setminus V(I_v)$ is closed in $\Max(R)$ equipped with the Zariski topology. 
\end{cor}

In the case of SP-domains $R$ with $J(R) \ne (0)$, we will see that whether $R$ has divisorial factorization or not is completely determined by the (inverse, or equivalently, Zariski) topology on $\Max(R)$. To this end, we introduce the following definition. 

\begin{defn}
    Let $X$ be a topological space. We say that $X$ is a $\star$-space if for each closed subset $C$ of $X$, we have that $C \setminus \overline{\text{int}(C)}$ is closed in $X$. 
\end{defn}

Note that if $X$ is extremally disconnected, then $X$ is a $\star$-space. Indeed, for every open set $U$ of $X$, $\overline{U}$ is open, hence if $C$ is closed, $C \setminus \overline{\text{int}(C)}$ is open. Also, if $X$ is a Hausdorff space and has only finitely many nonisolated points, then $X$ is a $\star$-space, since if $C$ is closed, then $C \setminus \overline{\text{int}(C)}$ is finite and hence closed.  

\begin{lemma}
    Let $R$ be an SP-domain and let $A \subseteq B$ be divisorial radical ideals of $R$. Then $AB$ is divisorial. 
\end{lemma}

\begin{proof}
    Since $R$ is an SP-domain, we have that $(AB)_v = J_1 J_2 \cdots J_t$ for some radical ideals $J_i$, and we can arrange that $J_1 = \sqrt{(AB)_v}$. Since $AB \subseteq (AB)_v \subseteq A \cap B = A = \sqrt{AB}$, we have $\sqrt{(AB)_v} = A$. So, $(AB)_v = AJ_2 \cdots J_t$. In $\Div(R)$, we have $A \times_v B = (AB)_v = A \times_v (J_2 \cdots J_t)_v$. Taking the $v$-product with $A^{-1}$ on each side yields $B = (J_2 \cdots J_t)_v$. Hence, $AB \subseteq (AB)_v = AJ_2 \cdots J_t \subseteq A(J_2 \cdots J_t)_v = AB$, hence $AB = (AB)_v$. 
\end{proof}

\begin{lemma}
    Let $R$ be an SP-domain and $A_1 \subseteq A_2 \subseteq \dots \subseteq A_n$ a finite chain of divisorial radical ideals. Then $\prod_{i=1}^n A_i$ is divisorial. 
\end{lemma}

\begin{proof}
    We proceed by induction. We have shown that the case $n=2$ holds in the previous lemma. Now, assume that the result holds for $n = k$, and consider the product $A_1 \cdots A_k A_{k+1}$. We have $(A_1 \cdots A_{k+1})_v = J_1 \cdots J_{t}$ for some radical ideals $J_i$, and we can arrange that $J_1 = \sqrt{(A_1 \cdots A_{k+1})_v} = A_1$. In the group $\Div(R)$, applying the induction hypothesis, we have $A_1 \times_v (A_2 \cdots A_{k+1})_v = A_1 \times_v A_2 \cdots A_{k+1} = A_1 \times_v (J_2 \cdots J_{t})_v$, and taking the $v$-product with $A^{-1}$ yields $A_2 \cdots A_{k+1} = (J_2 \cdots J_{t})_v$, hence $\prod_{i=1}^{k+1} A_i \subseteq (\prod_{i=1}^{k+1} A_i)_v = A_1 (\prod_{i=2}^{t} J_i) \subseteq  A_1 (\prod_{i=2}^{t} J_i)_v = \prod_{i=1}^{k+1} A_i$, hence $\prod_{i=1}^{k+1} A_i = (\prod_{i=1}^{k+1} A_i)_v$. 
\end{proof}

\begin{cor}
    Let $R$ be an SP-domain and let $I = J_1 \cdots J_t$, where each $J_i$ is a radical ideal, with $J_1 = \sqrt{I}$ and $J_1 \subseteq J_2 \subseteq \cdots \subseteq J_t$. Then $I_v = \prod_{i=1}^t (J_i)_v$. In particular, a nonzero ideal $A$ of $R$ is divisorial if and only if $A = J_1 \dots J_n$ for some divisorial radical ideals $J_i$ of $R$ with $J_i \subseteq J_{i+1}$ for each $i$.  
\end{cor}

\begin{proof}
    We have $I_v =  (\prod_{i=1}^t (J_i)_v)_v$. Each $(J_i)_v$ is a divisorial radical ideal of $R$ and satisfies $(J_1)_v \subseteq \cdots \subseteq (J_t)_v$. Hence, by Lemma 2.10, we have $\prod_{i=1}^t (J_i)_v$ is divisorial, thus, $I_v = (\prod_{i=1}^t (J_i)_v)_v = \prod_{i=1}^t (J_i)_v$.
\end{proof}

\textbf{Remark} Corollaries 2.5 and 2.11 together show that the set of integral divisorial ideals of an SP-domain with nonzero Jacobson radical is completely determined by the topology of $\Max(R)$. This result is also proved in \cite{TopInvariants} using different techniques.

\begin{thm}
    Let $R$ be an SP-domain. The following are equivalent. 
    \begin{itemize}
        \item[1)] For each nonzero radical ideal $J$ of $R$, $V(J) \setminus V(J_v)$ is closed in $\Max(R)$ equipped with the Zariski topology.
        \item[2)] Every nonzero radical ideal $J$ of $R$ factors as $J = J_v(J:_RJ_v)$. 
        \item[3)] $R$ has divisorial factorization.
        \item[4)] For each nonzero proper ideal $I$ of $R$, $V(I) \setminus V(I_v)$ is closed in $\Max(R)$ equipped with the Zariski topology.  
    \end{itemize}
\end{thm}

\begin{proof}
    $1) \iff 2)$ is given by Corollary 2.7.
    
    $2) \implies 3)$ Suppose that each nonzero radical ideal $J$ of $R$ factors as $J = J_v(J:_RJ_v)$. Let $I$ be an arbitrary nonzero proper ideal of $R$. Then $I = J_1 \cdots J_n$ for some radical ideals $J_i$, with $J_1 \subseteq J_2 \subseteq \dots \subseteq J_n$. Thus, we may write $I = (\prod_{i=1}^n (J_i)_v)B$, where $B = \prod_{i=1}^n (J_i:_R(J_i)_v)$. By Corollary 2.11, we have $I_v = (\prod_{i=1}^n (J_i)_v)_v = \prod_{i=1}^n (J_i)_v$, hence, $I = I_v B = I_v (I:_RI_v)$, the last equality following from Proposition 2.3. It follows that $R$ has divisorial factorization. 
    
    $3) \implies 2)$ and $4) \implies 1)$ are trivial. 
    
    $1) \implies 4)$ Let $I$ be a nonzero proper ideal of $R$. Then we can write $I = J_1 \dots J_n$ for some radical ideals $J_i$ with $J_1 \subseteq \cdots \subseteq J_n$ and $J_1 = \sqrt{I}$. Also, $I_v = \prod_{i=1}^n (J_i)_v$ by Corollary 2.11. Note that $V(I) = V(J_1)$ and $V(I_v) = V((J_1)_v)$. Hence, $V(I) \setminus V(I_v) = V(J_1) \setminus V((J_1)_v)$ is closed. 
\end{proof}

\begin{thm}
    Let $R$ be an SP-domain with $J(R) \ne (0)$. Then $R$ has divisorial factorization if and only if $\Max(R)$, with the inverse topology, is a $\star$-space.
\end{thm}

\begin{proof}
    The result is an immediate consequence of the condition 1) of Theorem 2.12, together with the characterization of the variety of a nonzero radical ideal $J$, namely $V(J_v) = \overline{\text{int}(V(J))}$, from Corollary 2.5.  
\end{proof}

\begin{lemma}
    Let $R$ be an SP-domain with nonzero Jacobson radical $J(R)$. Then a nonzero radical ideal $J$ of $R$ is invertible if and only if $V(J)$ is an open set of the inverse topology on $\Max(R)$.  
\end{lemma}

\begin{proof}
    First, suppose that $J$ is invertible. Then $V(J)$ is a basic open set in the inverse topology on $\Max(R)$. 
    Now, suppose that $V(J)$ is open. Then since $V(J)$ is also closed, if we let $C = \{M \in \Max(R): M \notin V(J)\}$ be the complement of $V(J)$, we have that $V(J) \cup C = \Max(R)$. Let $B = \bigcap_{M \in C} M$. Then as $C$ is closed, $V(B) = C$. We thus have that $J(R)= JB$. Indeed, each maximal ideal of $R$ contains precisely one of the ideals $J$ and $B$, hence, checking locally, we have $J(R)R_M = JR_M BR_M$ for each $M \in \Max(R)$. Thus, $J(R) = JB$. Since $R$ is an SP-domain, and $J(R) \ne (0)$, $J(R)$ is invertible. Indeed, let $a \in J(R) \setminus\{0\}$, then $\sqrt{aR}$ is invertible, and $\sqrt{aR} \subseteq J(R)$. Since $J(R)$ is the smallest nonzero radical ideal of $R$, we must have $\sqrt{aR} = J(R)$, hence, $J(R)$ is invertible. It follows that $R = J \cdot J(R)^{-1}B$, hence, $J$ is invertible. 
\end{proof}

We offer a new simple proof of the following result, which first appeared in \cite{TopInvariants} as Theorem 5.6. 

\begin{cor}
    Let $R$ be an SP-domain with nonzero Jacobson radical $J(R)$. Then $R$ is a G-Dedekind domain if and only if $\Max(R)$ is extremally disconnected. 
\end{cor}

\begin{proof}
    First, suppose that $\Max(R)$ is extremally disconnected, and let $J$ be a divisorial radical ideal of $R$. By Lemma 2.4, $V(J) = \overline{U}$ for some nonempty open set $U \subseteq \Max(R)$. Since $\Max(R)$ is extremally disconnected, $\overline{U}$ is open, and by Lemma 2.14, $J$ is invertible. Hence, every divisorial radical ideal is invertible. If $I$ is an arbitrary divisorial ideal of $R$, then we can write $I = J_1 \dots J_n$ for some radical ideals of $R$, with $J_i \subseteq J_{i+1}$. By Corollary 2.11, $I= \prod_{i=1}^n (J_i)_v$ is a product of divisorial radical ideals, which we showed must be invertible. Hence, $I$ is invertible. It follows that $R$ is a G-Dedekind domain. 

    Now, suppose that $R$ is a G-Dedekind domain, and let $U \subseteq \Max(R)$ be a nonempty open subset. Set $J = \bigcap_{M \in U} M$, then $J$ is divisorial by Lemma 2.4, and $V(J) = \overline{U}$. Since $R$ is G-Dedekind, $J$ is invertible, and by Lemma 2.14, $V(J)$ is thus open. Hence, $\overline{U}$ is open, and so $\Max(R)$ is extremally disconnected.   
\end{proof}

Let $Y$ be the set of all finite subsets of $\N$, and define the map $f: Y \to \bigcup_{k \in \N} \N^k$ as follows: for $S \in Y$, say $S = \{s_1, \dots, s_n\}$ with $s_i \le s_{i+1}$ for each $i$, $1 \le i \le n-1$, let $f(S) = (s_1, \dots, s_n) \in \N^n$. It follows that $f$ is an injective function, and since a countable union of countable sets is countable, we have that $\bigcup_{k \in \N} \N^k$ is countable, hence, $Y$ is countable. We will use this fact a few times.  

\begin{prop}
    Let $R$ be an SP-domain with $J(R) \ne (0)$. Then $\Max(R)$ is metrizable if and only if $R$ has at most countably many invertible ideals.  
\end{prop}

\begin{proof}
    A compact Hausdorff space is metrizable if and only if it is second countable, and since $\Max(R)$ is a Boolean space, we thus have that $\Max(R)$ is metrizable if and only if it has a countable basis. In fact, since $\Max(R)$ has a basis of clopen sets, it follows that $\Max(R)$ is metrizable if and only if it has a countable basis of clopen sets. By Lemma 2.14, the clopen sets of $\Max(R)$ correspond to invertible radical ideals, hence, $\Max(R)$ is metrizable if and only if there are only countably many invertible radical ideals. Now, let $I$ be an invertible ideal of $R$. Note that any radical ideal of $R$ dividing $I$ must also be invertible. Assuming that $R$ has only countably many invertible radical ideals, if we enumerate the invertible radical ideals of $R$ as $S=\{J_i: i \in \N\}$, then we can identify $I$ with a finite subset of $S$ in the following way. We first fix a factorization $I = J_{i_1} \cdots J_{i_n}$ with $J_{i_k} \in S$, then we identify $I$ with the collection $S_I := \{ J_{i_1}, \dots ,J_{i_n}\}$. It is readily seen that the map $I \mapsto S_I$ is injective. Since the set of all finite subsets of a countable set is countable, it follows that $R$ has only countably many invertible ideals. Hence, $\Max(R)$ is metrizable if and only if $R$ has only countably many invertible ideals. 
\end{proof}

Let $\Lambda$ be a nonempty set, then $2^{\Lambda}$ is the product space consisting of elements $(x_i)_{i \in \Lambda}$, where $x_i \in \{0,1\}$ for each $i \in \Lambda$. The next two results are likely known, however we include their easy proofs for completeness. 

\begin{prop}
    Let $X$ be a Boolean space. Then $X$ is homeomorphic to a closed subspace of $2^{\Lambda}$ for some set $\Lambda$. For any nonempty set $\Gamma$, the closed subspace of $2^{\Gamma}$ are Boolean spaces. 
\end{prop}

\begin{proof}
    Let $\{U_i: \in \Lambda\}$ be a basis of clopen sets for $X$, and define the map $f: X \to 2^{\Lambda}$ by $f(x)_i = \chi_{U_i}(x)$, where $\chi_{U_i}$ is the characteristic map for the set $U_i$. It is easily checked that $f$ is a continuous and injective map, and since $X$ is compact and $2^{\Lambda}$ is Hausdorff, $f$ is a closed map, hence, $f(X)$ is a closed subspace of $2^{\Lambda}$. 

    First, recall that by Tychonoff's Theorem, $2^{\Gamma}$ is compact. 
    Since a compact space is a Boolean space if and only if it has a basis of clopen sets, to show that $2^{\Gamma}$ is Boolean, it suffices to provide a basis of clopen sets. For each $j \in \Gamma$, let $\pi_j: 2^{\Gamma} \to \{0,1\}$ be the projection map onto the $j$th coordinate. Then a basic open set of $2^{\Gamma}$, say $U$, must have a corresponding finite set $S_U = \{i_1, \dots, i_n\} \subseteq \Gamma$ such that for each $i_j \in S_U$, $\pi_{i_j}(U) = \{x_{i_j}\} \subseteq \{0,1\}$ is a singleton, and for $i \in \Gamma \setminus S_U$, $\pi_i(U) = \{0,1\}$. Then $U^c$ is open, since $\pi_{i_j}(U^c) = \{0,1\}\setminus \{x_{i_j}\}$ is a singleton, and for each $i \notin S_U$, $\pi_{i}(U^c) = \{0,1\}$. It follows that $U$ is clopen, hence, $2^{\Gamma}$ is a Boolean space.  
\end{proof}

\begin{cor}
    Let $X$ be a metrizable Boolean space. Then $X$ is homeomorphic to a closed subspace of $2^{\N}$, and every closed subspace of $2^{\N}$ is a metrizable Boolean space.  
\end{cor}

\begin{proof}
    Since $X$ is a metrizable Boolean space, it is second countable, so it has a countable basis, say $\{U_n\}_{n \in \N}$. Since $X$ is Boolean, it is compact and has a basis of clopen sets, say $\{W_i\}_{i \in \Lambda}$. Since $W_i$ is closed, each $W_i$ is also compact. For each $x \in W_i$, there exists a $j_x \in \N$ such that $x \in U_{j_x} \subseteq W_i$. Hence, $W_i = \bigcup_{x \in W_i} U_{j_x}$. By compactness of $W_i$, there exists a finite subcover, say $W_i = \bigcup_{j=1}^{k_i} U_{n_j}$. It follows that each $W_i$ is a finite union of the sets $U_n$. Thus, we may identify each clopen set $W_i$ with a finite set $\{U_{n_j}\}_{j=1}^{k_i}$. Since the set of all finite subsets of a countable set is countable, it follows that $\Lambda$ must be countable. Hence, $X$ has a countable basis of clopen sets. Now, following the proof of Proposition 2.17, we see that $X$ is homeomorphic to a closed subspace of $2^{\N}$. 

    Conversely, each closed subspace of $2^{\N}$ is a metrizable Boolean space, by Proposition 2.17 and the fact that a closed subspace of a metrizable space is metrizable.  
\end{proof}

\begin{lemma}
    Let $X$ be a metrizable Boolean space. Then $X$ is a $\star$-space if and only if $X$ has only finitely many nonisolated points. 
\end{lemma}

\begin{proof}
    We prove the contrapositive. Suppose that $X$ has infinitely many nonisolated points. Let $Y$ denote the set of nonisolated points of $X$. Since $X \setminus Y$ is open, $Y$ is closed, and since $X$ is compact, so is $Y$. Since $X$ is metrizable, $Y$ is sequentially compact, and so it follows that there exists a sequence of points $y_n \in Y$ and $y \ne y_n$ for all $n \in \N$ such that $\lim_{n \to \infty} y_n = y \in Y$. Moreover, we may arrange that $y_n \ne y_m$ for all $n \ne m$ in $\N$. 

    Now, we may construct a sequence of open balls $U_n$ centered at $y_n$ such that $\overline{U_n} \cap \overline{U_m} = \emptyset$ for $n \ne m$. Let $C = \overline{\bigcup_{n \in \N} U_{2n}} \cup \{y_{2n+1}: n \in \N\}$. Note that $C$ is closed, since $\overline{\{y_{2n+1}: n \in \N\}} = \overline{\{y_{2n+1}: n \in \N\}} \cup \{y\}$, and $y \in C$ since $\lim_{n \to \infty} y_{2n} = y$ and $\{y_{2n}: n \in \N\} \subseteq \bigcup_{n \in \N} U_{2n} \subseteq \overline{\bigcup_{n \in \N} U_{2n}}$. 
    Furthermore, we claim that $\overline{\Int(C)} = \overline{\bigcup_{n \in \N} U_{2n}}$. Indeed, first note that $U_{2m+1} \cap \overline{\bigcup_{n \in \N} U_{2n}} = \emptyset$ for all $m \in \N$. Hence, $\{y_{2n+1}: n \in \N\} \cap \overline{\bigcup_{n \in \N} U_{2n}} = \emptyset$. Thus, if $y_{2m+1} \in \Int(C)$, we must have $y_{2m+1} \in \Int(\{y_{2n+1}: n \in \N\})$. However, since these points are nonisolated, $\Int(\{y_{2n+1}: n \in \N\}) = \emptyset$. It follows that $\Int(C) \subseteq  \overline{\bigcup_{n \in \N} U_{2n}}$. Since $\bigcup_{n \in \N} U_{2n} \subseteq \Int(C)$, we have $\overline{\bigcup_{n \in \N} U_{2n}} \subseteq \overline{\Int(C)}$, hence, $\overline{\Int(C)} = \overline{\bigcup_{n \in \N} U_{2n}}$. Thus, $C \setminus \overline{\Int(C)} =\{y_{2n+1}: n \in \N\}$, which is not closed since $\lim_{n \to \infty} y_{2n+1} = y$ and $y \ne y_{2n+1}$ for any $n \in \N$. It follows that $X$ is not a $\star$-space. 
\end{proof}

\begin{thm}
    Let $R$ be an SP-domain with $J(R) \ne (0)$, and suppose that $R$ has at most countably many invertible ideals. Then $R$ has weak factorization if and only if $R$ has divisorial factorization. 
\end{thm}

\begin{proof}
    Suppose $R$ has divisorial factorization. By Theorem 2.13, $X := \Max(R)$ must be a $\star$-space. Since $R$ is assumed to only have countably many invertible ideals, Proposition 2.16 implies that $X$ is metrizable. Hence, by Lemma 2.19, $X$ has only finitely many nonisolated points. By Lemma 1.7, this implies that $R$ has weak factorization. The other direction is clear. 
\end{proof}

\begin{examp}
    Let $Y_1$ and $Y_2$ be Boolean $\star$-spaces. Then it is easy to see that the topological sum $X = Y_1 \bigsqcup Y_2$ is a Boolean $\star$-space. We use this fact to construct an SP-domain $R$ with nonzero Jacobson radical such that $R$ has divisorial factorization, but $R$ does not have weak factorization and $R$ is not G-Dedekind. 

    Let $Y_1$ be the ordinal space $\omega + 1$ and let $Y_2$ be the Stone-\v{C}ech compactification of $\N$, $\beta \N$, so that $Y_1$ has exactly one nonisolated point, and thus is a (Boolean) $\star$-space, and $Y_2$ is well known to be extremally disconnected, and thus is a (Boolean) $\star$-space. Let $X = Y_1 \bigsqcup Y_2$, so that $X$ is a Boolean $\star$-space. Let $R$ be an SP-domain with nonzero Jacobson radical such that $\Max(R)$ is homeomorphic to $X$. Then $R$ has divisorial factorization by Theorem 2.13. However, since $X$ has infinitely many nonisolated points, $R$ does not have weak factorization, and since $X$ contains a convergent sequence, $X$ is not extremally disconnected, thus $R$ is not G-Dedekind. 
\end{examp}

    We recall the definition of a generalized Dedekind domain. 

    \begin{defn}
        A domain $R$ is a generalized Dedekind domain if $R$ is strongly discrete Pr\"ufer and each ideal of $R$ has finitely many minimal prime ideals. 
    \end{defn}

    Generalized Dedekind domains were first defined in \cite{popescu1984class}, and have been thoroughly studied over the years. Observe that a 1-dimensional generalized Dedekind domain is a Dedekind domain. 

    \begin{defn}
        Let $R$ be a domain, $P$ a prime ideal of $R$, and $I$ a proper ideal of $R$. We define the coheight of $P$ to be
        \begin{equation*}
            \coht(P) = \dim R/P,
        \end{equation*}
        and we define the coheight of $I$ to be $\coht(I) = \sup_{Q \in \Min(I)} \coht(Q)$. 
    \end{defn}

\begin{defn}
    For an ideal $I$ of a domain $R$, define $\tilde{I} = \bigcap_{P \in \Min(I)} IR_P \cap R$.
\end{defn}

By Corollary 3.4 of \cite{Popescu}, any product of prime ideals of a generalized Dedekind domain is divisorial, and by Theorem 3.3.6 of \cite{Factoringideals}, the divisorial ideals of a generalized Dedekind domain are exactly the ideals of the form $JP_1 \dots P_n$, where the $P_i$ are comaximal prime ideals and $J$ is an invertible ideal of $R$. Combining these facts, we have that the product of any divisorial ideals of $R$ remains divisorial. 

Recall that a domain $R$ is said to be h-local if each nonzero element of $R$ is contained in only finitely many maximal ideals of $R$ and every nonzero prime ideal of $R$ is contained in a unique maximal ideal of $R$. 

\begin{thm}
    Let $R$ be a generalized Dedekind domain. Then the following are equivalent.
    \begin{itemize}
        \item[1)] $R$ has divisorial factorization. 
        \item[2)] Every nonzero ideal of $R$ is divisorial.
        \item[3)] $R$ is h-local.
        \item[4)] $R$ has pseudo-Dedekind factorization.
        \item[5)] $R$ has weak invertible-prime factorization.      
        \item[6)] $R$ has weak factorization. 
    \end{itemize}
\end{thm}

\begin{proof}
    $1) \implies 2)$ Let $I$ be a nonzero proper ideal of $R$. Since a strongly discrete Pr\"ufer domain satisfies the ascending chain condition on prime ideals, for any nonzero prime ideal $P$ of $R$, $\coht(P)$ is finite. Since $I$ has only finitely many minimal primes, it follows that $\coht(I)$ is finite. We will induct on $\coht(I)$. Assume first that $\coht(I) = 0$, thus, all minimal prime ideals of $I$ are maximal ideals. Write $\Min(I) = \{M_1, \dots, M_n\}$, and so $I = \prod_{i=1}^n M_i^{e_i}$ for some positive integers $e_i$. Since $R$ is generalized Dedekind, the maximal ideals of $R$ are all invertible, hence, $I$ is invertible, and thus divisorial. Now assume that all ideals of coheight $k$ are divisorial, and suppose that $\coht(I) = k+1$. Then we can write $I = I_vB$ for some ideal $B$ of $R$. Write $\Min(I) = \{P_1, \dots, P_n\}$. Then observe that $I \subseteq I_v \subseteq \tilde{I} = \prod_{i=1}^n P_i^{e_i}$ for suitable $e_i \in \N$. It follows that $\tilde{I} = \tilde{I_v}$, and so in particular, the equation $I = I_vB$ shows that $I \subseteq B$, but $B$ is not contained in any minimal prime of $I$. It follows that $\coht(B) \le k$, hence, $B$ is divisorial. Since a product of divisorial ideals in a generalized Dedekind domain is divisorial, it follows that $I$ is divisorial.

    $2) \implies 1)$ is clear. The implication $2) \implies 3)$ is Proposition 3.6 of \cite{Popescu}, and $3) \implies 4)$ is an immediate consequence of Theorem 3.3.6 of \cite{Factoringideals}. The implication $4) \implies 5)$ is trivial. 

    $5) \implies 2)$ follows from the fact that products of divisorial ideals of a generalized Dedekind domain are divisorial, and every nonzero prime ideal of a generalized Dedekind domain is divisorial. The implications $6) \implies 1)$ and $2) \implies 6)$ are trivial.
\end{proof}

    The next example shows that if $R$ is a domain with divisorial factorization, then it is not necessary that all of its overrings also have divisorial factorization. 

\begin{examp}
    Let $R = \Z[X]$. By Theorem 1.9 of \cite{GDedekind}, or by the easy fact that a UFD is a G-Dedekind domain, $R$ is a $G$-Dedekind domain, and therefore, every nonzero ideal $I$ of $R$ factors as $I = I_v\Tr(I)$. In particular, $R$ has divisorial factorization. Let $T = \Z + X\Q[X]$. Then $T$ is an overring of $R$, and moreover, $T$ is well-known to be a generalized Dedekind domain. However, $T$ is not h-local, since the height one prime ideal $X\Q[X]$ is contained in infinitely many maximal ideals of the form $p\Z + X\Q[X]$, with $p$ prime in $\Z$. It follows by Theorem 2.25 that $T$ does not have divisorial factorization. 
\end{examp}

\begin{lemma}
    Let $R$ be a local, integrally closed Noetherian domain with maximal ideal $M$. Then $R$ has divisorial factorization if and only if $R$ is a UFD. 
\end{lemma}

\begin{proof}
    Suppose that $R$ is not a UFD. Then $R$ has a height one prime ideal that is not principal, say $P$. By Nakayama's Lemma, $P \ne MP$. Thus, there exists $y \in P \setminus MP$. Consider the ideal $I = yR + P^2 + MP$. Observe that $I \subseteq P$, and $\sqrt{P^2} = P \subseteq \sqrt{I} \subseteq P$, so $\sqrt{I} = P$. We also have that $IR_P = PR_P$, hence, $I_v = P$. However, if $I = P$, then Nakayama's Lemma gives that $yR + P^2 = P$. However, if this is the case, then $P \subseteq yR + MP \subseteq P$ implies that $yR + MP = P$, so $yR = P$ by another application of Nayakama's Lemma. This is a contradiction, as $P$ is not principal. It follows that $I \ne I_v = P$. If $I = I_vB$ for some ideal $B$ of $R$, then we must have that $B \ne R$, hence, $B \subseteq M$. However, $y \in I = I_vB \subseteq I_vM = PM$, which contradicts our choice of $y$. It follows that $I \ne I_vB$ for any ideal $B$ of $R$, thus, $R$ does not have divisorial factorization. 

    On the other hand, clearly a UFD is a G-Dedekind domain, and hence has divisorial factorization. 
\end{proof}

\begin{thm}
    Let $R$ be an integrally closed Noetherian domain. Then the following are equivalent. 
    \begin{itemize}
        \item[1)] $R$ has divisorial factorization. 
        \item[2)] For each maximal ideal $M$ of $R$, $R_M$ is a UFD.
        \item[3)] $R$ is a G-Dedekind domain.  
    \end{itemize}
\end{thm}

\begin{proof}
    $1) \implies 2)$ Let $M$ be a maximal ideal of $R$ and let $I$ be a nonzero ideal of $R_M$. Then $I = JR_M$, where $J = I\cap R$, and $J = J_vB$ for some ideal $B$ of $R$. Since $R$ is Noetherian, we have that $J_vR_M = (JR_M)_v = I_v$, hence $I = I_vBR_M$, so every nonzero ideal $I$ of $R_M$ factors as $I_vB$ for some ideal $B$ of $R_M$. Thus, Lemma 2.27 gives us that $R_M$ is a UFD.

    $2) \implies 3)$ Since $R$ is a Krull domain, it suffices to show that each height one prime ideal $P$ of $R$ is invertible. For each maximal ideal $M$, $R_M$ is a UFD, hence $PR_M$ is principal. As $R$ is Noetherian, $P$ is finitely generated, hence, $P$ must be invertible. 

    $3) \implies 1)$ This part is trivial. 
\end{proof}

\begin{cor}
    Let $R$ be an integrally closed Noetherian domain. Then $R$ has weak factorization if and only if $R$ is Dedekind. 
\end{cor} 
\begin{proof}
    Suppose that $R$ has weak factorization, and let $I$ be a nonzero, proper ideal of $R$. Then $I = I_vM_1^{e_1} \dots M_n^{e_n}$ for some maximal ideals $M_i$ of $R$ and nonnegative integers $e_i$. Theorem 2.28 gives us that $R$ is G-Dedekind, hence each height one prime ideal of $R$ is invertible. As $I_v$ is invertible, it is equal to $R$ or it is the $v$-product of height one primes of $R$, say $I_v = (P_1^{r_1} \dots P_k^{r_k})_v = P_1^{r_1} \dots P_k^{r_k}$. It follows that $I = P_1^{r_1} \dots P_k^{r_k}M_1^{e_1} \dots M_n^{e_n}$, so every ideal is a product of prime ideals. It follows that $R$ is Dedekind.   
\end{proof}

\section*{Acknowledgment} 
    I would like to thank Jim Coykendall for the many helpful conversations we had and for helping me to polish this paper.  

\printbibliography

\end{document}